\documentclass[hidelinks,onefignum,onetabnum]{siamart251216}

\usepackage{amsfonts}
\usepackage{mathtools}
\usepackage{graphicx}
\usepackage{epstopdf}
\ifpdf
  \DeclareGraphicsExtensions{.eps,.pdf,.png,.jpg}
\else
  \DeclareGraphicsExtensions{.eps}
\fi

\newsiamremark{remark}{Remark}
\newsiamremark{hypothesis}{Hypothesis}
\crefname{hypothesis}{Hypothesis}{Hypotheses}
\newsiamthm{claim}{Claim}
\newsiamremark{fact}{Fact}
\crefname{fact}{Fact}{Facts}

\headers{Energy- and volume-preserving integrators}{B. McKeon and A. F. Hegarty}

\title{Energy- and volume-preserving integrators for Hamiltonian systems\thanks{\textbf{Funding:} This work has emanated from research conducted with the financial support of Taighde {\'E}ireann -- Research Ireland under Grant number 18/CRT/6049.}}

\author{Ben McKeon\thanks{MACSI, Department of Mathematics and Statistics, University of Limerick, Limerick, Ireland
  (\email{mckeon.ben@ul.ie}).}
\and Alan F. Hegarty\thanks{MACSI, Department of Mathematics and Statistics, University of Limerick, Limerick, Ireland
  (\email{alan.hegarty@ul.ie}).}}

\ifpdf
\hypersetup{
  pdftitle={Energy- and volume-preserving integrators for Hamiltonian systems},
  pdfauthor={B. McKeon and A. F. Hegarty}
}
\fi

\begin{document}

\maketitle

\begin{abstract}
We construct the energy--volume split, a family of one-step methods for Hamiltonian systems with two or more degrees of freedom in which two momenta enter only through an additive term \(\tfrac12(p_1^2 + p_2^2)\).
This class contains every Hamiltonian of the form \(\tfrac12\lvert\mathbf{p}\rvert^2 + V(\mathbf{q})\), in addition to certain non-separable systems.
Writing this pair of momenta in polar form and replacing the radius by the energy gives a change of variables with unit Jacobian determinant in which the energy is a coordinate.
The remaining dynamics split into parts that are each Hamiltonian in their own variables, and integrating each part with the symplectic Euler method preserves volume.
Composition then gives consistent methods of arbitrarily high order that simultaneously conserve energy and preserve volume.
The same methods may also be combined with rotations of the momenta, extending them to systems such as charged-particle motion in an electromagnetic field.
We compare these methods with symplectic methods and discrete-gradient methods on the planar Kepler problem, the H\'enon--Heiles system, and a problem from galactic dynamics with a logarithmic potential.
Our methods are more accurate than the symplectic methods and comparable to or more accurate than the discrete-gradient methods.
At second order, our method is the most accurate in every example, and the energy error of our methods stays at machine precision at every order, without drifting.
\end{abstract}



\section{Introduction}
In recent decades, geometric numerical integrators, which are designed to preserve geometric invariants associated with the flows they approximate, have received considerable attention~\cite{Hairer2006, Feng2010, SanzSerna2018}.
Among them, symplectic integrators for Hamiltonian systems are especially popular, with applications including celestial mechanics~\cite{Mikkola2020, Rein2012}, molecular dynamics~\cite{Leimkuhler2015, Thompson2022}, and geometric optics~\cite{Ohno2020, McKeon2023}.
Despite their popularity, however, symplectic integrators require a degree of compromise.
For Hamiltonians whose only first integral is the Hamiltonian itself, Ge and Marsden showed that an energy-conserving symplectic method must reproduce the exact flow up to a reparametrization of time~\cite{Ge1988}.
Since exact flows rarely have closed forms, any practical method must give up either symplecticity or exact energy conservation.

Giving up symplecticity does not necessarily require us to give up all structure, however.
Every symplectic map preserves phase-space volume, but for two or more degrees of freedom the converse fails, with volume-preserving maps forming a strictly larger class~\cite{Feng1995}.
By Liouville's theorem, the exact flow of every Hamiltonian system is volume-preserving~\cite[Section~VI.9]{Hairer2006}, making it free from attractors or sources.
A volume-preserving method cannot introduce them through numerical dissipation either~\cite{McLachlan2003}, so volume preservation is worth keeping in its own right.

Ge and Marsden's argument relies solely on symplecticity, so it does not rule out a method that preserves volume and conserves energy exactly.
Such a method would preserve the microcanonical measure that phase-space volume induces on each energy surface~\cite{Khinchin1949}.
The exact flow leaves this measure invariant, with error bounds for computed long-time averages relying on its preservation~\cite{Tupper2005}.

Energy- and volume-preserving methods have been studied before, but only in restricted settings.
McLachlan and Quispel split a Hamiltonian system into parts that each evolve a single position--momentum pair \((q_i, p_i)\) with all other variables held fixed~\cite{McLachlan1998}.
The exact flow of each part conserves energy and preserves volume, and so does any composition of these flows.
In general, though, these flows cannot be evaluated exactly, and approximating them using the implicit midpoint rule or a discrete-gradient method retains only volume or only energy, respectively.

Building on this work, the same authors later constructed an explicit energy- and volume-preserving splitting method for separable Hamiltonians~\cite{McLachlan2003}.
However, their method requires a quadratic kinetic term and a potential term that is biquadratic, or can be made biquadratic by a linear change of variables.
Nonetheless, several cubic potentials satisfy this criterion, including the well-known H\'enon--Heiles potential.

Chartier and Faou preserve energy and volume exactly for a piecewise-smooth approximation of a general Hamiltonian, where a modified Hamiltonian is conserved instead of the original one~\cite{Chartier2008}.
In more general terms, Tupper asserted that preserving energy and volume simultaneously was ``unrealistic''~\cite[p.~567]{Tupper2005}, noting that ``no general purpose integrator for Hamiltonian systems is known that preserves both these quantities''~\cite[p.~579]{Tupper2005}.

In a subsequent preprint~\cite{Tupper2006}, Tupper went further and established a negative result.
He showed that no consistent, energy-conserving integrator from a broad class of methods preserves area (that is, volume in a two-dimensional phase space) for all Hamiltonian systems with a single degree of freedom.
Methods in this class, which he calls \emph{computationally reasonable}, depend on the Hamiltonian \(H\) and its derivatives only at a finite number of points~\cite[Definition~2]{Tupper2006}.
Included in Tupper's definition are explicit and implicit Runge--Kutta methods, Taylor series methods, and projection methods, while the exact flow is excluded by design.
With only a single degree of freedom, the inability to simultaneously preserve energy and volume arises because, in two dimensions, area preservation and symplecticity are equivalent.
Locally, any energy- and area-preserving map acts on each energy surface as a time-rescaling of the exact flow~\cite[Lemma~3]{Tupper2006}, which is the simplest case of Ge and Marsden's result.

McLachlan and Quispel had earlier sought general area- and integral-preserving integrators for two-dimensional systems in a list of open problems~\cite[Problem~9]{McLachlan2002}.
Tupper's result settles this problem in the negative for computationally reasonable methods.
For \(n \ge 2\) degrees of freedom, where volume preservation is strictly weaker than symplecticity, Tupper conjectured that his result still holds.
He proved this only for integrators satisfying one of two additional conditions, however.
The first of these conditions~\cite[Condition~7]{Tupper2006} is that any variables absent from \(H\) are left unchanged.
The second condition~\cite[Condition~9]{Tupper2006} stipulates that for an uncoupled Hamiltonian \(H = \sum_i g(q_i, p_i)\), the method integrates each position--momentum pair independently with the same map.
Without either of these conditions, his conjecture remains open.

Here, however, we show that energy- and volume-preserving methods exist for a broad class of Hamiltonian systems with two or more degrees of freedom, thus giving a partial answer to the related open problem of constructing geometric integrators for systems that preserve volume and an integral~\cite[Problem~8]{McLachlan2002}.
Our methods conserve energy by construction through a change of variables, in which we write the momenta \(p_1\) and \(p_2\) in polar form \((\rho, \theta)\) before eliminating the radius \(\rho\) in favor of the energy \(E = H(\mathbf{q},\mathbf{p})\).
This change of variables has unit Jacobian determinant, so it preserves phase-space volume.
It breaks down only where \(p_1 = p_2 = 0\), so our methods are not defined for such states.

With \(E\) held fixed, we then follow the approach described in~\cite{Feng1995} and split the dynamics into two planar flows in the pairs \((q_1, \theta)\) and \((q_2, \theta)\), and, when \(n \ge 3\), a canonical flow in the remaining variables \((q_3, \dots, q_n, p_3, \dots, p_n)\).
Each of these flows is Hamiltonian in its own variables, so integrating it with the symplectic Euler method preserves volume.
We call the resulting family of methods the \emph{energy--volume split}.
Since each step requires \(H\) and \(\nabla H\) only at finitely many points, our methods are computationally reasonable in Tupper's sense, unlike the exact flows required in~\cite{McLachlan1998}.
Furthermore, because energy is already conserved, each substep only needs to preserve volume, so, in contrast with~\cite{McLachlan2003}, we impose no restriction on the form of the potential.
Our construction needs an angle in a momentum plane and hence at least two degrees of freedom, consistent with Tupper's result for \(n = 1\).

This paper has two objectives.
The first is to show that it is possible to construct consistent, computationally reasonable methods of arbitrarily high order that conserve energy exactly and preserve volume for Hamiltonians in which two momenta enter only through an additive term \(\tfrac12(p_1^2+p_2^2)\).
Examples include every Hamiltonian of the form \(\tfrac12\lvert \mathbf{p}\rvert^2 + V(\mathbf{q})\) and also non-separable systems where \(\mathbf{q}\) may be coupled to \((p_3, \dots, p_n)\) but not to \((p_1, p_2)\).
Composing our methods with a rotation applied to \(\mathbf{p}\) further extends them to systems that split into such a rotation and a Hamiltonian of the form \(\tfrac12\lvert\mathbf{p}\rvert^2 + V(\mathbf{q})\), such as charged-particle motion in an electromagnetic field.

The second objective is to demonstrate that our methods are competitive with established integrators.
Specifically, we compare the energy--volume split at first, second, and fourth order with symplectic methods and discrete-gradient methods of the same orders on the planar Kepler problem, the H\'enon--Heiles system, and a logarithmic potential from galactic dynamics~\cite[Section~2.3]{Binney2008}.
For the H\'enon--Heiles system, we also include the explicit method of McLachlan and Quispel~\cite{McLachlan2003}.

The remainder of the paper is organized as follows.
\Cref{sec:setting} fixes the class of Hamiltonians we consider and collects the definitions we use before stating our main result in \cref{thm:main}.
In \cref{sec:method}, we construct the energy--volume split, prove \cref{thm:main}, and show how our methods may be composed with momentum rotations without sacrificing energy conservation or volume preservation.
We present the results of our numerical experiments in \cref{sec:numerics} and provide our conclusions in \cref{sec:conclusions}.

\section{Setting and main result}
\label{sec:setting}
Throughout, we assume \(H\colon \mathbb{R}^{2n} \to \mathbb{R}\) is smooth and \(\mathbf{z} = (\mathbf{q}, \mathbf{p}) \in \mathbb{R}^{2n}\).
As in~\cite{Tupper2006}, we regard a one-step method as a map \(\Phi\) that takes a Hamiltonian \(H\), a state \(\mathbf{z}\), and a step size \(h\), and returns a state \(\Phi(H, \mathbf{z}, h) \in \mathbb{R}^{2n}\) or is undefined, as often happens for implicit methods when \(h\) is too large in magnitude.
For a given Hamiltonian \(H\), we abbreviate \(\Phi(H, \mathbf{z}, h)\) as \(\Phi_h(\mathbf{z})\), and one step of the method advances an approximation \(\mathbf{z}^k\) at time \(t^k = kh\) to \(\mathbf{z}^{k+1} = \Phi_h(\mathbf{z}^k)\).

Following~\cite[Definition~4]{Tupper2006}, we call a one-step method consistent at \(\mathbf{z}\) if
\begin{equation}
    \label{eq:consistent}
    \lim_{h \to 0} \frac{\lvert S_h(\mathbf{z}) - \Phi(H, \mathbf{z}, h) \rvert}{h} = 0,
\end{equation}
where \(S_t\) denotes the exact flow map of \(H\).
A method is then consistent if~\cref{eq:consistent} holds at every \(\mathbf{z}\) where \(\Phi(H, \mathbf{z}, h)\) is defined for all sufficiently small \(h\).

The methods we construct apply to the following class of Hamiltonians.

\begin{definition}[The class \(\mathcal{H}\)]
    \label{def:class}
    For \(n \ge 2\), let \(\mathcal{H}\) be the class of Hamiltonians of the form
    \begin{equation}
        \label{eq:class}
        H(\mathbf{q},\mathbf{p}) = \tfrac12\left(p_1^2 + p_2^2\right) + F(\mathbf{q}, p_3, \dots, p_n),
    \end{equation}
    where \(F\) depends on \(\mathbf{q}\) alone when \(n = 2\).
\end{definition}

\begin{remark}
    \label{rem:relabel}
    The choice of the pair \((p_1, p_2)\) in~\cref{eq:class} is made purely for notational convenience.
    If instead two momenta \(p_i\) and \(p_j\), \(i \neq j\), enter \(H\) only through \(\tfrac12(p_i^2 + p_j^2)\), relabeling the degrees of freedom so that these become \(p_1\) and \(p_2\) ensures \(H\) is in \(\mathcal{H}\).
    This relabeling permutes the pairs \((q_k, p_k)\) together, making it a volume-preserving change of variables, and so our methods also apply readily in this case.
\end{remark}

For a multi-index \(\alpha \in \mathbb{N}_0^{2n}\), we write \(\partial^{\alpha}\) for the corresponding mixed partial derivative with respect to \((\mathbf{q},\mathbf{p})\).

\begin{definition}[Computationally reasonable {\cite[Definition~2]{Tupper2006}}]
    \label{def:comp-reasonable}
    A one-step method is computationally reasonable for a Hamiltonian \(H\) if, for every state \(\mathbf{z} \in \mathbb{R}^{2n}\) and step size \(h\), there exist finitely many points \(\mathbf{y}^1, \dots, \mathbf{y}^m \in \mathbb{R}^{2n}\) and multi-indices \(\alpha_1, \dots, \alpha_m\) with the following property.
    If \(\tilde H\) satisfies
    \begin{equation}
        \label{eq:comp-reasonable}
        \partial^{\alpha_j}\tilde H(\mathbf{y}^j) = \partial^{\alpha_j}H(\mathbf{y}^j),
        \qquad j = 1, \dots, m,
    \end{equation}
    the two steps \(\Phi(\tilde H, \mathbf{z}, h)\) and \(\Phi(H, \mathbf{z}, h)\) coincide whenever both are defined.
\end{definition}

Furthermore, computational reasonableness is preserved under composition.

\begin{lemma}
    \label{lem:cr-composition}
    Let \(\Phi_A\) and \(\Phi_B\) both be one-step methods that are computationally reasonable for \(H\).
    Then the composition \(\Phi(H, \mathbf{z}, h) = \Phi_B\bigl(H, \Phi_A(H, \mathbf{z}, h), h\bigr)\), defined whenever both steps are defined, is computationally reasonable for \(H\).
\end{lemma}

\begin{proof}
    Fix \(\mathbf{z}\) and \(h\), and let \(\mathbf{y}^1, \dots, \mathbf{y}^\ell\) and their multi-indices be those given by \cref{def:comp-reasonable} for \(\Phi_A\) at \(\mathbf{z}\) with \(h\).
    If \(\Phi_A(H, \mathbf{z}, h)\) is undefined, so too is \(\Phi(H, \mathbf{z}, h)\), and we require no further points.
    Otherwise, let \(\hat{\mathbf{z}} = \Phi_A(H, \mathbf{z}, h)\), and let \(\mathbf{y}^{\ell+1}, \dots, \mathbf{y}^m\) and their multi-indices be those for \(\Phi_B\) at \(\hat{\mathbf{z}}\) with \(h\).
    Suppose then that \(\tilde H\) satisfies~\cref{eq:comp-reasonable} at \(\mathbf{y}^1, \dots, \mathbf{y}^m\), and that \(\Phi(\tilde H, \mathbf{z}, h)\) and \(\Phi(H, \mathbf{z}, h)\) are both defined.
    Since \(\Phi(\tilde H, \mathbf{z}, h)\) is defined, \(\Phi_A(\tilde H, \mathbf{z}, h)\) must also be defined, and as \(\Phi_A\) is computationally reasonable, \(\Phi_A(\tilde H, \mathbf{z}, h) = \hat{\mathbf{z}}\).
    Hence
    \begin{equation}
        \label{eq:cr-composition}
        \Phi(\tilde H, \mathbf{z}, h) = \Phi_B(\tilde H, \hat{\mathbf{z}}, h) = \Phi_B(H, \hat{\mathbf{z}}, h) = \Phi(H, \mathbf{z}, h),
    \end{equation}
    since \(\Phi_B\) is computationally reasonable.
\end{proof}

\begin{definition}[Energy conservation]
    \label{def:energy}
    A one-step method conserves energy for a Hamiltonian \(H\) if
    \begin{equation}
        \label{eq:energy}
        H\bigl(\Phi_h(\mathbf{z})\bigr) = H(\mathbf{z})
    \end{equation}
    for all \(h\) and all \(\mathbf{z}\) in the domain of \(\Phi_h\).
\end{definition}

\begin{definition}[Volume preservation]
    \label{def:volume}
    A one-step method preserves volume for a Hamiltonian \(H\) if its Jacobian \(\Phi_h'(\mathbf{z})\) satisfies
    \begin{equation}
        \label{eq:volume}
        \det \Phi_h'(\mathbf{z}) = 1
    \end{equation}
    for all \(h\) and all \(\mathbf{z}\) in the domain of \(\Phi_h\).
\end{definition}

Our main result is the following.

\begin{theorem}
    \label{thm:main}
    For every integer \(r \ge 1\), there exists a one-step method that, for every \(H \in \mathcal{H}\),
    \begin{romannum}
        \item is at least of order \(r\), and hence consistent;
        \item is computationally reasonable;
        \item conserves energy; and
        \item preserves volume.
    \end{romannum}
\end{theorem}

\section{Construction of the methods and proof of the main result}
\label{sec:method}
In this section we construct the energy--volume split, namely a base method and variants of every even order.
We then prove that these methods have the properties stated in \cref{thm:main}.
We write \(\boldsymbol{\xi} = (q_3, \dots, q_n)\) and \(\boldsymbol{\eta} = (p_3, \dots, p_n)\), which are both empty when \(n = 2\).
Since our change of variables requires \((p_1, p_2) \neq (0, 0)\), we consider only states that satisfy this condition throughout.

\subsection{Energy coordinates}
\label{sec:coordinates}
To build energy conservation into our methods, we first change to non-canonical variables that include the energy.
We write the canonical momenta \(p_1\) and \(p_2\) in polar coordinates,
\begin{equation}
    \label{eq:polar}
    p_1 = \rho \cos\theta,
    \qquad
    p_2 = \rho \sin\theta,
\end{equation}
where \(\rho = \sqrt{p_1^2 + p_2^2}\) is the radius and \(\theta\) is the polar angle in the \((p_1, p_2)\) plane, defined modulo \(2\pi\).
Since \(H \in \mathcal{H}\), the energy depends on \(p_1\) and \(p_2\) only through the radius,
\begin{equation}
    \label{eq:energy-polar}
    E = H(\mathbf{q}, \mathbf{p}) = \tfrac12 \rho^2 + F(\mathbf{q}, \boldsymbol{\eta}).
\end{equation}
At fixed \(\mathbf{q}\) and \(\boldsymbol{\eta}\), the radius is therefore determined by the energy,
\begin{equation}
    \label{eq:rho}
    \rho = \rho(\mathbf{q}, \boldsymbol{\eta}; E) = \sqrt{2\bigl(E - F(\mathbf{q}, \boldsymbol{\eta})\bigr)},
\end{equation}
which is defined for \(E > F(\mathbf{q}, \boldsymbol{\eta})\), or equivalently, by~\cref{eq:energy-polar}, for \((p_1, p_2) \neq (0, 0)\).
We may thus eliminate \(\rho\) in favor of \(E\), which gives the change of variables
\begin{align}
    \Psi \colon (\mathbf{q}, \mathbf{p}) &\mapsto (\mathbf{q}, E, \theta, \boldsymbol{\eta}), \label{eq:chart} \\
    \Psi^{-1} \colon (\mathbf{q}, E, \theta, \boldsymbol{\eta}) &\mapsto (\mathbf{q}, p_1, p_2, \boldsymbol{\eta}). \label{eq:chart-inverse}
\end{align}

\begin{lemma}
    \label{lem:chart}
    With the variables ordered as in~\cref{eq:chart}, the maps \(\Psi\) and \(\Psi^{-1}\) both have unit Jacobian determinant, and are thus volume-preserving.
\end{lemma}

\begin{proof}
    It suffices to consider \(\Psi^{-1}\), whose components are explicit by~\cref{eq:polar,eq:rho}, and whose Jacobian is
    \begin{equation}
        \label{eq:chart-jacobian}
        \left(\Psi^{-1}\right)' =
        \begin{pmatrix}
            \mathbf{I}_n & \mathbf{0}_{n \times 1} & \mathbf{0}_{n \times 1} & \mathbf{O}_{n \times (n-2)} \\
            \cos\theta \, (\nabla_{\mathbf{q}} \rho)^\top & \cos\theta / \rho & -\rho \sin\theta & \cos\theta \, (\nabla_{\boldsymbol{\eta}} \rho)^\top \\
            \sin\theta \, (\nabla_{\mathbf{q}} \rho)^\top & \sin\theta / \rho & \rho \cos\theta & \sin\theta \, (\nabla_{\boldsymbol{\eta}} \rho)^\top \\
            \mathbf{O}_{(n-2) \times n} & \mathbf{0}_{(n-2) \times 1} & \mathbf{0}_{(n-2) \times 1} & \mathbf{I}_{n-2}
        \end{pmatrix},
    \end{equation}
    where \(\mathbf{I}_m\), \(\mathbf{O}_{m \times k}\), and \(\mathbf{0}_{m \times 1}\) denote the \(m \times m\) identity matrix, the \(m \times k\) null matrix, and the zero vector in \(\mathbb{R}^m\), respectively, with \(\mathbf{O}_m = \mathbf{O}_{m \times m}\).
    The last block row and column are empty when \(n = 2\).
    Expanding along the rows of the identity blocks leaves
    \begin{equation}
        \label{eq:chart-det}
        \det
        \begin{pmatrix}
            \cos\theta / \rho & -\rho \sin\theta \\
            \sin\theta / \rho & \rho \cos\theta
        \end{pmatrix}
        = \cos^2\theta + \sin^2\theta = 1,
    \end{equation}
    and hence \(\Psi\) also has unit Jacobian determinant.
\end{proof}
We now write Hamilton's equations in the new variables.
Since \(H \in \mathcal{H}\), we have \(\dot p_1 = -\partial_{q_1} F\) and \(\dot p_2 = -\partial_{q_2} F\).
Differentiating~\cref{eq:polar} and substituting these gives
\begin{equation}
    \label{eq:thetadot}
    \dot\theta
    = \frac{p_1 \dot p_2 - p_2 \dot p_1}{\rho^2}
    = \frac{\partial_{q_1} F \, p_2 - \partial_{q_2} F \, p_1}{\rho^2}.
\end{equation}
Then, substituting~\cref{eq:polar} into~\cref{eq:thetadot} and into \(\dot q_1 = p_1\) and \(\dot q_2 = p_2\), we obtain
\begin{subequations}
    \label{eq:new-eom}
    \begin{align}
        \dot q_1 &= \rho \cos\theta, &
        \dot q_2 &= \rho \sin\theta, &
        \dot\theta &= \frac{\partial_{q_1} F\, \sin\theta - \partial_{q_2} F\, \cos\theta}{\rho},
        \label{eq:new-eom-split} \\
        \dot{\boldsymbol{\xi}} &= \nabla_{\boldsymbol{\eta}} F, &
        \dot{\boldsymbol{\eta}} &= -\nabla_{\boldsymbol{\xi}} F, &
        \dot E &= 0,
        \label{eq:new-eom-rest}
    \end{align}
\end{subequations}
with \(F\) and its derivatives evaluated at \((\mathbf{q}, \boldsymbol{\eta})\) and \(\rho = \rho(\mathbf{q}, \boldsymbol{\eta}; E)\).
The equations of motion for \(\boldsymbol{\xi}\) and \(\boldsymbol{\eta}\) do not change.

\subsection{The base method}
\label{sec:one-step}
With energy conserved by construction, it remains to integrate~\cref{eq:new-eom} in a way that preserves volume.
We split the transformed system into parts, each of which is Hamiltonian in its own set of variables, and integrate each part with a map that is symplectic in that set.
Each such map preserves volume, and, by \cref{lem:chart}, so too does the resulting method in the original variables.
However, the pairs \((q_1, \theta)\) and \((q_2, \theta)\) are not canonical in \((\mathbf{q}, \mathbf{p})\) phase space, so symplecticity in each set of variables does not necessarily make the overall method symplectic.

Writing~\cref{eq:new-eom} as \(\dot{\mathbf{w}} = \mathbf{f}(\mathbf{w})\), with \(\mathbf{w} = (\mathbf{q}, E, \theta, \boldsymbol{\eta})\), we split \(\mathbf{f}\) as
\begin{equation}
    \label{eq:split}
    \mathbf{f} = \mathbf{f}^{[1]} + \mathbf{f}^{[2]} + \mathbf{f}^{[3]},
\end{equation}
where, for Hamiltonians \(K_1 = \rho \sin\theta\) and \(K_2 = -\rho \cos\theta\), \(\mathbf{f}^{[1]}\) and \(\mathbf{f}^{[2]}\) generate
\begin{subequations}
    \label{eq:K-eom}
    \begin{alignat}{3}
        \mathbf{f}^{[1]} &\colon\quad &
        \dot q_1 &= \partial_\theta K_1 = \rho \cos\theta, &\qquad
        \dot\theta &= -\partial_{q_1} K_1 = \phantom{-}\frac{\partial_{q_1} F \, \sin\theta}{\rho},
        \label{eq:K1-eom} \\
        \mathbf{f}^{[2]} &\colon &
        \dot q_2 &= \partial_\theta K_2 = \rho \sin\theta, &
        \dot\theta &= -\partial_{q_2} K_2 = -\frac{\partial_{q_2} F \, \cos\theta}{\rho},
        \label{eq:K2-eom}
    \end{alignat}
\end{subequations}
with all other variables held fixed and using \(\partial_{q_i} \rho = -\partial_{q_i} F / \rho\), which follows from~\cref{eq:rho}.
Thus treating \(q_1\) or \(q_2\) as position and \(\theta\) as momentum, \(\mathbf{f}^{[1]}\) and \(\mathbf{f}^{[2]}\) are Hamiltonian in \((q_1, \theta)\) and \((q_2, \theta)\).
Likewise, \(\mathbf{f}^{[3]}\) takes the equations for \(\boldsymbol{\xi}\) and \(\boldsymbol{\eta}\) in~\cref{eq:new-eom-rest}, which are Hamilton's equations for \(F\) in the remaining canonical variables.

Each of the three fields \(\mathbf{f}^{[j]}\) generates a flow \(S_t^{[j]}\), and the composition
\begin{equation}
    \label{eq:lie-trotter}
    S_h^{[3]} \circ S_h^{[2]} \circ S_h^{[1]}
\end{equation}
approximates the exact flow of~\cref{eq:new-eom} to first order~\cite[Section~II.5]{Hairer2006}.
With \(S_h^{[1]}\) and \(S_h^{[2]}\) advancing \(\theta\) in turn, its change over a step is split between \(\mathbf{f}^{[1]}\) and \(\mathbf{f}^{[2]}\).

We approximate each flow \(S_h^{[j]}\) by one symplectic Euler step~\cite[eq.~(VI.3.1)]{Hairer2006}, applied to \(K_1\) in \((q_1, \theta)\), to \(K_2\) in \((q_2, \theta)\), and to \(F\) in \((\boldsymbol{\xi}, \boldsymbol{\eta})\).
Using~\cref{eq:K-eom,eq:new-eom-rest}, a single step consists of the three maps
\begin{subequations}
    \label{eq:substeps}
    \begin{align}
        \varphi_h^{[1]} \colon \quad
        &\begin{aligned}
            \theta^{k+1/2} &= \theta^k + h \frac{\partial_{q_1} F(q_1^k, q_2^k, \boldsymbol{\xi}^k, \boldsymbol{\eta}^k)}{\rho(q_1^k, q_2^k, \boldsymbol{\xi}^k, \boldsymbol{\eta}^k; E)} \sin\theta^{k+1/2}, \\[1ex]
            q_1^{k+1} &= q_1^k + h \rho(q_1^k, q_2^k, \boldsymbol{\xi}^k, \boldsymbol{\eta}^k; E) \cos\theta^{k+1/2},
        \end{aligned}
        \label{eq:substep-1} \\[2ex]
        \varphi_h^{[2]} \colon \quad
        &\begin{aligned}
            \hphantom{\theta^{k+1/2}}\mathllap{\theta^{k+1}} &= \theta^{k+1/2} - h \frac{\partial_{q_2} F(q_1^{k+1}, q_2^k, \boldsymbol{\xi}^k, \boldsymbol{\eta}^k)}{\rho(q_1^{k+1}, q_2^k, \boldsymbol{\xi}^k, \boldsymbol{\eta}^k; E)} \cos\theta^{k+1}, \\[1ex]
            q_2^{k+1} &= q_2^k + h \rho(q_1^{k+1}, q_2^k, \boldsymbol{\xi}^k, \boldsymbol{\eta}^k; E) \sin\theta^{k+1},
        \end{aligned}
        \label{eq:substep-2} \\[2ex]
        \varphi_h^{[3]} \colon \quad
        &\begin{aligned}
            \hphantom{\theta^{k+1/2}}\mathllap{\boldsymbol{\eta}^{k+1}} &= \boldsymbol{\eta}^k - h \nabla_{\boldsymbol{\xi}} F(q_1^{k+1}, q_2^{k+1}, \boldsymbol{\xi}^k, \boldsymbol{\eta}^{k+1}), \\[1ex]
            \boldsymbol{\xi}^{k+1} &= \boldsymbol{\xi}^k + h \nabla_{\boldsymbol{\eta}} F(q_1^{k+1}, q_2^{k+1}, \boldsymbol{\xi}^k, \boldsymbol{\eta}^{k+1}).
        \end{aligned}
        \label{eq:substep-3}
    \end{align}
\end{subequations}
The maps \(\varphi_h^{[1]}\) and \(\varphi_h^{[2]}\) are implicit in \(\theta^{k+1/2}\) and \(\theta^{k+1}\), which are uniquely determined for \(h\lvert\partial_{q_1} F\rvert < \rho\) and \(h\lvert\partial_{q_2} F\rvert < \rho\), respectively.
The map \(\varphi_h^{[3]}\) is explicit if \(\nabla_{\boldsymbol{\xi}} F\) does not depend on \(\boldsymbol{\eta}\), and is implicit otherwise.
Composing these maps and changing back to canonical variables, our base method is
\begin{equation}
    \label{eq:method}
    \Phi_h = \Psi^{-1} \circ \varphi_h^{[3]} \circ \varphi_h^{[2]} \circ \varphi_h^{[1]} \circ \Psi.
\end{equation}
Each step begins by applying \(\Psi\) to compute \(E = H(\mathbf{q}^k, \mathbf{p}^k)\) and \(\theta^k\), and ends by applying \(\Psi^{-1}\) to recover \(p_1^{k+1}\) and \(p_2^{k+1}\).
\begin{proposition}
    \label{prop:order}
    For every \(H \in \mathcal{H}\), the base method \(\Phi_h\) is at least of order one.
\end{proposition}

\begin{proof}
    Fix \(\mathbf{z}\) and let \(\mathbf{w} = \Psi(\mathbf{z})\).
    Since \((p_1, p_2) \neq (0, 0)\), we have \(\rho > 0\) at \(\mathbf{w}\).
    The equations for the new angle and momentum in~\cref{eq:substeps} are of the form \(\mathbf{x} = \mathbf{x}^k + h \mathbf{g}(\mathbf{x})\), with \(\mathbf{g}\) smooth near \(\mathbf{w}\).
    The remaining equations are explicit once these are solved.
    By the implicit function theorem, each map \(\varphi_h^{[j]}\) is smooth in \(\mathbf{w}\) and in \(h\) for sufficiently small \(h\), and satisfies
    \begin{equation}
        \label{eq:substep-expansion}
        \varphi_h^{[j]}(\mathbf{w}) = \mathbf{w} + h \mathbf{f}^{[j]}(\mathbf{w}) + \mathcal{O}(h^2),
        \qquad j = 1, 2, 3.
    \end{equation}
    Composing these three expansions and using~\cref{eq:split} gives
    \begin{equation}
        \label{eq:composition-expansion}
        \begin{aligned}
            \bigl(\varphi_h^{[3]} \circ \varphi_h^{[2]} \circ \varphi_h^{[1]}\bigr)(\mathbf{w}) &= \mathbf{w} + h \bigl(\mathbf{f}^{[1]} + \mathbf{f}^{[2]} + \mathbf{f}^{[3]}\bigr)(\mathbf{w}) + \mathcal{O}(h^2) \\
            &= \mathbf{w} + h \mathbf{f}(\mathbf{w}) + \mathcal{O}(h^2).
        \end{aligned}
    \end{equation}
    The exact flow \(\tilde S_h\) of~\cref{eq:new-eom} has the same expansion, so
    \begin{equation}
        \label{eq:transformed-local-error}
        \tilde S_h(\mathbf{w}) - \bigl(\varphi_h^{[3]} \circ \varphi_h^{[2]} \circ \varphi_h^{[1]}\bigr)(\mathbf{w}) = \mathcal{O}(h^2).
    \end{equation}
    Finally, \(S_h = \Psi^{-1} \circ \tilde S_h \circ \Psi\), and \(\Psi^{-1}\) is smooth near \(\mathbf{w}\) and independent of \(h\), so the local error \(\lvert S_h(\mathbf{z}) - \Phi_h(\mathbf{z}) \rvert\) is \(\mathcal{O}(h^2)\).
\end{proof}

\subsection{Higher-order variants}
\label{sec:variants}
We construct higher-order variants of the base method by composing \(\Phi_h\) with its adjoint \(\Phi_h^* = \Phi_{-h}^{-1}\)~\cite[Section~II.3]{Hairer2006}, where \(\Phi_{-h}\) denotes~\cref{eq:method} with \(h\) replaced by \(-h\).
Since \(\Psi\) does not depend on \(h\), we have
\begin{equation}
    \label{eq:adjoint}
    \Phi_h^* = \Psi^{-1} \circ \varphi_h^{[1]*} \circ \varphi_h^{[2]*} \circ \varphi_h^{[3]*} \circ \Psi,
\end{equation}
where \(\varphi_h^{[j]*} = \bigl(\varphi_{-h}^{[j]}\bigr)^{-1}\) is the adjoint symplectic Euler step for the same Hamiltonian.

\begin{corollary}
    \label{cor:compositions}
    For every \(H \in \mathcal{H}\), the compositions
    \begin{align}
        \Phi_h^{(2)} &= \Phi_{h/2}^* \circ \Phi_{h/2}, \label{eq:comp2}\\
        \Phi_h^{(2k+2)} &= \Phi_{\gamma_1 h}^{(2k)} \circ \Phi_{\gamma_2 h}^{(2k)} \circ \Phi_{\gamma_1 h}^{(2k)}, \qquad k \ge 1, \label{eq:comp-recursive}
    \end{align}
    with \(\gamma_1 = 1/(2 - 2^{1/(2k+1)})\) and \(\gamma_2 = 1 - 2\gamma_1\), are such that \(\Phi_h^{(2k)}\) is at least of order \(2k\) for every \(k \ge 1\).
\end{corollary}

\begin{proof}
    The composition \(\Phi_h^{(2)}\) is symmetric by construction and, since \(\Phi_h^*\) has the same order as \(\Phi_h\)~\cite[Theorem~II.3.1]{Hairer2006}, at least of order one by \cref{prop:order}.
    Symmetric methods are of even order~\cite[Theorem~II.3.2]{Hairer2006}, so \(\Phi_h^{(2)}\) is at least of order two.
    Now suppose that, for some \(k \ge 1\), \(\Phi_h^{(2k)}\) is symmetric and at least of order \(2k\).
    The coefficients \(\gamma_1\) and \(\gamma_2\) satisfy \(2\gamma_1 + \gamma_2 = 1\) and \(2\gamma_1^{2k+1} + \gamma_2^{2k+1} = 0\)~\cite{Suzuki1990, Yoshida1990}, so \(\Phi_h^{(2k+2)}\) is at least of order \(2k+1\) by~\cite[Theorem~II.4.1]{Hairer2006}.
    As \(\Phi_h^{(2k+2)}\) is a symmetric composition of \(\Phi_h^{(2k)}\), it is also symmetric, and hence at least of order \(2k+2\), since symmetric methods are of even order.
    The result follows by induction on \(k\).
\end{proof}

\subsection{Properties}
\label{sec:properties}
\begin{proposition}
    \label{prop:comp-reasonable}
    For every \(H \in \mathcal{H}\), the base method \(\Phi_h\) and the methods \(\Phi_h^{(2k)}\) for \(k \ge 1\) are computationally reasonable.
\end{proposition}

\begin{proof}
    Inserting \(\Psi \circ \Psi^{-1}\) between the substeps of \(\Phi_h\) gives the factorization into one-step methods on phase space
    \begin{equation}
        \label{eq:method-factorized}
        \Phi_h = \bigl(\Psi^{-1} \circ \varphi_h^{[3]} \circ \Psi\bigr) \circ \bigl(\Psi^{-1} \circ \varphi_h^{[2]} \circ \Psi\bigr) \circ \bigl(\Psi^{-1} \circ \varphi_h^{[1]} \circ \Psi\bigr),
    \end{equation}
    and~\cref{eq:adjoint} factorizes similarly.
    Each map \(\varphi_h^{[j]}\) is a symplectic Euler step for \(K_1\), \(K_2\), or \(F\), and \(\varphi_h^{[j]*}\) is its adjoint.
    Both are partitioned Runge--Kutta methods and hence computationally reasonable~\cite[Section~2]{Tupper2006}.
    Through~\cref{eq:class,eq:rho}, the values and derivatives of \(K_1\), \(K_2\), and \(F\) at any point are determined by those of \(H\) at a single point, so these steps are also computationally reasonable for \(H\).
    Since \(\Psi\) requires \(H\) only at the initial state and \(\Psi^{-1}\) requires \(F\) only at the final state, each factor in~\cref{eq:method-factorized} is computationally reasonable, and the result follows from \cref{lem:cr-composition}, applied to~\cref{eq:method-factorized}, to its adjoint, and in turn to each \(\Phi_h^{(2k)}\).
\end{proof}

\begin{theorem}
    \label{thm:energy}
    For every \(H \in \mathcal{H}\), the base method \(\Phi_h\) and the methods \(\Phi_h^{(2k)}\) for \(k \ge 1\) conserve energy.
\end{theorem}

\begin{proof}
    Let \(\mathbf{z}^k\) be in the domain of \(\Phi_h\).
    A single step computes \(E = H(\mathbf{z}^k)\) via \(\Psi\), and every map in~\cref{eq:substeps} treats \(E\) as a fixed parameter.
    The step ends by recovering \(p_1^{k+1} = \rho^{k+1} \cos\theta^{k+1}\) and \(p_2^{k+1} = \rho^{k+1} \sin\theta^{k+1}\), where \(\rho^{k+1} = \rho(\mathbf{q}^{k+1}, \boldsymbol{\eta}^{k+1}; E)\), so by~\cref{eq:class,eq:rho},
    \begin{equation}
        \label{eq:energy-proof}
        H(\mathbf{z}^{k+1}) = \tfrac12 \bigl(\rho^{k+1}\bigr)^2 + F(\mathbf{q}^{k+1}, \boldsymbol{\eta}^{k+1}) = E = H(\mathbf{z}^k).
    \end{equation}
    The adjoint maps in~\cref{eq:adjoint} also treat \(E\) as a fixed parameter, so the same argument applies to \(\Phi_h^*\), and hence to each \(\Phi_h^{(2k)}\), which is a composition of \(\Phi_h\) and \(\Phi_h^*\).
\end{proof}

\begin{theorem}
    \label{thm:volume}
    For every \(H \in \mathcal{H}\), the base method \(\Phi_h\) and the methods \(\Phi_h^{(2k)}\) for \(k \ge 1\) preserve volume.
\end{theorem}

\begin{proof}
    Since \(\Psi\) and \(\Psi^{-1}\) are volume-preserving by \cref{lem:chart}, it remains to show that each substep in~\cref{eq:substeps} has unit Jacobian determinant.
    Implicit differentiation of~\cref{eq:substep-1} gives
    \begin{equation}
        \label{eq:jacobian-1}
        \bigl(\varphi_h^{[1]}\bigr)' =
        \begin{pmatrix}
            \delta_1 - \kappa_1 / \delta_1 & \ast & h\, \partial_\theta^2 K_1 / \delta_1 & \ast \\
            \mathbf{0}_{n \times 1} & \mathbf{I}_n & \mathbf{0}_{n \times 1} & \mathbf{O}_{n \times (n-2)} \\
            -h\, \partial_{q_1}^2 K_1 / \delta_1 & \ast & 1 / \delta_1 & \ast \\
            \mathbf{0}_{(n-2) \times 1} & \mathbf{O}_{(n-2) \times n} & \mathbf{0}_{(n-2) \times 1} & \mathbf{I}_{n-2}
        \end{pmatrix},
    \end{equation}
    where \(\delta_1 = 1 + h\, \partial_{q_1} \partial_\theta K_1\) and \(\kappa_1 = h^2\, \partial_\theta^2 K_1\, \partial_{q_1}^2 K_1\).
    All derivatives of \(K_1\) are taken at \((q_1^k, \theta^{k+1/2})\), and \(\ast\) denotes entries not needed to calculate the determinant.
    As in~\cref{eq:chart-jacobian}, the last block row and column are empty when \(n = 2\).
    Expanding along the rows of the identity blocks then leaves
    \begin{equation}
        \label{eq:det-1}
        \det \bigl(\varphi_h^{[1]}\bigr)'
        = \frac{1}{\delta_1} \biggl(\delta_1 - \frac{\kappa_1}{\delta_1}\biggr) + \frac{\kappa_1}{\delta_1^2}
        = 1.
    \end{equation}
    A similar calculation for~\cref{eq:substep-2} gives a Jacobian of the same form as~\cref{eq:jacobian-1}, with nontrivial entries corresponding only to \(q_2\) and \(\theta\), where \(\delta_2 = 1 + h\, \partial_{q_2} \partial_\theta K_2\) and \(\kappa_2 = h^2\, \partial_\theta^2 K_2\, \partial_{q_2}^2 K_2\), with all derivatives taken at \((q_2^k, \theta^{k+1})\).
    Again, expanding along the rows of the identity blocks gives
    \begin{equation}
        \label{eq:det-2}
        \det \bigl(\varphi_h^{[2]}\bigr)'
        = \frac{1}{\delta_2} \biggl(\delta_2 - \frac{\kappa_2}{\delta_2}\biggr) + \frac{\kappa_2}{\delta_2^2}
        = 1.
    \end{equation}
    Finally, implicit differentiation of~\cref{eq:substep-3} gives
    \begin{equation}
        \label{eq:jacobian-3}
        \bigl(\varphi_h^{[3]}\bigr)' =
        \begin{pmatrix}
            \mathbf{I}_2 & \mathbf{O}_{2 \times (n-2)} & \mathbf{O}_2 & \mathbf{O}_{2 \times (n-2)} \\
            \ast & \mathbf{I}_{n-2} + h \mathbf{F}_{\boldsymbol{\eta\xi}} - h^2 \mathbf{F}_{\boldsymbol{\eta\eta}} \mathbf{N} \mathbf{F}_{\boldsymbol{\xi\xi}} & \mathbf{O}_{(n-2) \times 2} & h \mathbf{F}_{\boldsymbol{\eta\eta}} \mathbf{N} \\
            \mathbf{O}_2 & \mathbf{O}_{2 \times (n-2)} & \mathbf{I}_2 & \mathbf{O}_{2 \times (n-2)} \\
            \ast & -h \mathbf{N} \mathbf{F}_{\boldsymbol{\xi\xi}} & \mathbf{O}_{(n-2) \times 2} & \mathbf{N}
        \end{pmatrix},
    \end{equation}
    where \(\mathbf{F}_{\boldsymbol{\xi\xi}}\), \(\mathbf{F}_{\boldsymbol{\xi\eta}}\), \(\mathbf{F}_{\boldsymbol{\eta\xi}} = \mathbf{F}_{\boldsymbol{\xi\eta}}^\top\), and \(\mathbf{F}_{\boldsymbol{\eta\eta}}\) are the blocks of the Hessian of \(F\) with respect to \((\boldsymbol{\xi}, \boldsymbol{\eta})\), and \(\mathbf{N} = (\mathbf{I}_{n-2} + h \mathbf{F}_{\boldsymbol{\xi\eta}})^{-1}\).
    All derivatives of \(F\) are taken at \((q_1^{k+1}, q_2^{k+1}, \boldsymbol{\xi}^k, \boldsymbol{\eta}^{k+1})\).
    Expanding along the rows of the identity blocks leaves the determinant of the \(\boldsymbol{\xi}\) and \(\boldsymbol{\eta}\) blocks, which factorize as
    \begin{equation}
        \label{eq:jacobian-3-factorized}
        \begin{pmatrix}
            \mathbf{I}_{n-2} & h \mathbf{F}_{\boldsymbol{\eta\eta}} \\
            \mathbf{O}_{n-2} & \mathbf{I}_{n-2}
        \end{pmatrix}
        \begin{pmatrix}
            \mathbf{I}_{n-2} + h \mathbf{F}_{\boldsymbol{\eta\xi}} & \mathbf{O}_{n-2} \\
            -h \mathbf{N} \mathbf{F}_{\boldsymbol{\xi\xi}} & \mathbf{N}
        \end{pmatrix},
    \end{equation}
    and hence
    \begin{equation}
        \label{eq:det-3}
        \det \bigl(\varphi_h^{[3]}\bigr)'
        = \det\bigl(\mathbf{I}_{n-2} + h \mathbf{F}_{\boldsymbol{\eta\xi}}\bigr) \det \mathbf{N}
        = \frac{\det\bigl((\mathbf{I}_{n-2} + h \mathbf{F}_{\boldsymbol{\xi\eta}})^\top\bigr)}{\det\bigl(\mathbf{I}_{n-2} + h \mathbf{F}_{\boldsymbol{\xi\eta}}\bigr)}
        = 1.
    \end{equation}
    For the adjoint, each map \(\varphi_{-h}^{[j]}\) is the corresponding substep with \(h\) replaced by \(-h\).
    The sign of \(h\) is inconsequential in calculating the determinant, and so \(\varphi_{-h}^{[j]}\) and its inverse \(\varphi_h^{[j]*}\) both have unit Jacobian determinant.
    The same argument applied to~\cref{eq:adjoint} then shows that \(\Phi_h^*\) preserves volume, and hence so does each \(\Phi_h^{(2k)}\), being a composition of \(\Phi_h\) and \(\Phi_h^*\).
\end{proof}

\begin{proof}[Proof of {{\cref{thm:main}}}]
    Given an integer \(r \ge 1\), take the base method \(\Phi_h\) if \(r = 1\), and otherwise \(\Phi_h^{(2k)}\) with \(2k \ge r\).
    By \cref{prop:order,cor:compositions}, this method is, for every \(H \in \mathcal{H}\), at least of order \(r\), and hence consistent.
    It is also computationally reasonable by \cref{prop:comp-reasonable}, conserves energy by \cref{thm:energy}, and preserves volume by \cref{thm:volume}.
\end{proof}

\subsection{Composition with momentum rotations}
\label{sec:rotations}
Some Hamiltonian systems outside \(\mathcal{H}\) can be split into a part within \(\mathcal{H}\) and a rotation of the momenta at a fixed position.
For example, charged-particle motion is often written in terms of the velocity \(\mathbf{v}\) instead of the canonical momentum \(\mathbf{p}\)~\cite{Hairer2018, He2015, Qin2013}.
The magnetic term rotates \(\mathbf{v}\) about the field, and the remaining terms are Hamilton's equations for \(\tfrac12\lvert\mathbf{v}\rvert^2 + V(\mathbf{q})\).

\begin{proposition}
    \label{prop:rotation}
    Let \(H \in \mathcal{H}\) be of the form \(\tfrac12\lvert\mathbf{p}\rvert^2 + V(\mathbf{q})\), and let \(\mathbf{Q}_h \in \mathrm{SO}(n)\) be a smooth function of \(\mathbf{q}\).
    Then the map
    \begin{equation}
        \label{eq:rotation-factor}
        \mathbf{R}_h \colon (\mathbf{q}, \mathbf{p}) \mapsto \bigl(\mathbf{q},\, \mathbf{Q}_h(\mathbf{q})\, \mathbf{p}\bigr)
    \end{equation}
    conserves energy and preserves volume, and may be composed with the methods of \cref{thm:main} without loss of either property.
\end{proposition}

\begin{proof}
    Orthogonality of \(\mathbf{Q}_h\) gives \(\lvert\mathbf{Q}_h \mathbf{p}\rvert = \lvert\mathbf{p}\rvert\), so the kinetic term is unchanged.
    Since \(\mathbf{R}_h\) leaves \(\mathbf{q}\) fixed, the potential is evaluated at the same position, and hence \(H\bigl(\mathbf{R}_h(\mathbf{z})\bigr) = H(\mathbf{z})\).
    The Jacobian of \(\mathbf{R}_h\) is
    \begin{equation}
        \label{eq:rotation-jacobian}
        \mathbf{R}_h' =
        \begin{pmatrix}
            \mathbf{I}_n & \mathbf{O}_n \\
            \ast & \mathbf{Q}_h
        \end{pmatrix},
    \end{equation}
    where \(\ast\) again denotes entries not needed to calculate the determinant.
    As \(\mathbf{R}_h'\) is block triangular, \(\det \mathbf{R}_h' = \det \mathbf{Q}_h = 1\).
\end{proof}

\section{Numerical experiments}
\label{sec:numerics}
Here we compare the energy and position errors of the energy--volume split with those of symplectic methods and discrete-gradient methods.
At first order, we use the symplectic Euler method and the Itoh--Abe discrete-gradient method~\cite{Itoh1988}.
Then, at second order, we use the St\"ormer--Verlet method~\cite[Section~II.3]{Hairer2006}, obtained by composing the symplectic Euler method with its adjoint as in~\cref{eq:comp2}.
For a second-order energy-conserving method, we use the symmetrized Itoh--Abe method in~\cite{Eidnes2022}, which averages the Itoh--Abe discrete gradient and its adjoint.
Finally, at fourth order, we apply the triple-jump composition~\cref{eq:comp-recursive} with \(k = 1\)~\cite{Suzuki1990, Yoshida1990} to both second-order methods.
Composing the St\"ormer--Verlet method in this way produces the fourth-order symplectic integrator of Forest and Ruth~\cite{Forest1990}.
Likewise, triple-jump composition of the symmetrized Itoh--Abe method yields a fourth-order discrete-gradient method previously applied to problems posed on Riemannian manifolds~\cite[Section~5.1]{Celledoni2020}.
For the H\'enon--Heiles system, we include McLachlan and Quispel's method~\cite{McLachlan2003} at first, second, and fourth order, with the higher-order methods also obtained by composition.

For all experiments, we examine the relative energy error of each method at every step over the interval \(t \in [0, 1024]\) with \(h = 2^{-5}\).
In addition, we calculate the position error of each method at \(t = 8\) in the Euclidean norm, measuring it against the exact solution where one is available and estimating it by successive differences otherwise.
We carried out these computations with the Python package \texttt{evolute}~\cite{McKeon2026}, which is archived on Zenodo.

First, we consider the planar Kepler problem, whose Hamiltonian is given by
\begin{equation}
    \label{eq:kepler}
    H(\mathbf{q}, \mathbf{p}) = \tfrac12\bigl(p_1^2 + p_2^2\bigr) - \frac{1}{\sqrt{q_1^2 + q_2^2}},
\end{equation}
with initial values \(\mathbf{q}(0) = (1.0, 0.1)^\top\) and \(\mathbf{p}(0) = (0.2, 0.9)^\top\), from which we compute the energy \(E = H(\mathbf{q}(0), \mathbf{p}(0)) \approx -0.57004\).

\begin{figure}[htbp]
    \centering
    \includegraphics{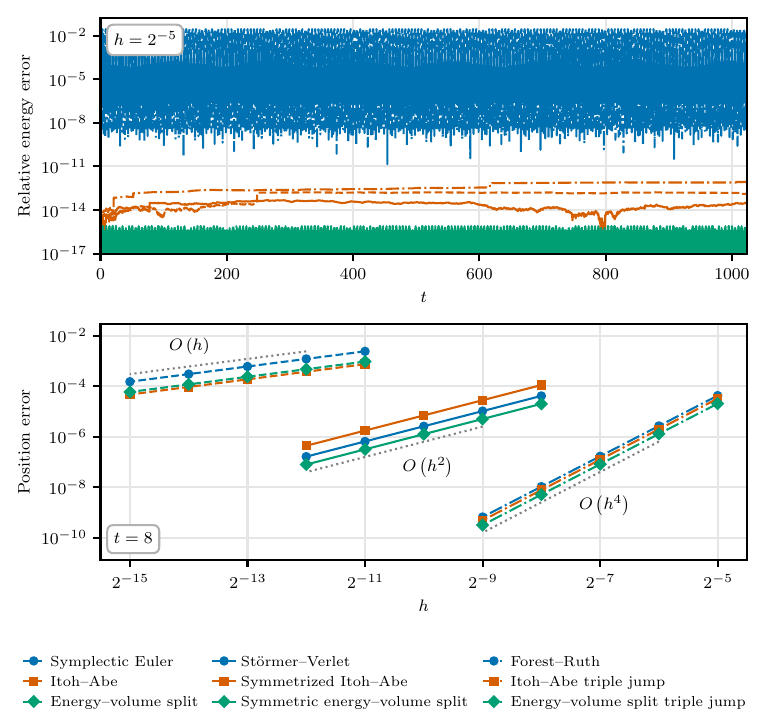}
    \caption{Relative energy error (top) and position error (bottom) for all methods applied to the planar Kepler problem~\cref{eq:kepler}.}
    \label{fig:kepler}
\end{figure}

The relative energy error of each method for the planar Kepler problem is shown in the top panel of~\cref{fig:kepler}.
The energy errors of the symplectic methods are difficult to distinguish from one another, and although they are clearly nonzero, they remain bounded over long times, consistent with~\cite[Section~IX.8]{Hairer2006}.
For discrete-gradient methods, however, each step conserves only the energy of the state it starts from.
Rounding errors can carry over from one step to the next, causing the energy error to drift over multiple steps.
By \cref{thm:energy}, \(H(\mathbf{z}^k) = E\) for all \(k\), so in exact arithmetic it makes no difference whether \(E\) is calculated once at the beginning or at each step.
When implementing our methods in finite-precision arithmetic, we choose to compute \(E\) once from the initial values and hold it fixed.
As a result, the energy error of the energy--volume split stays at machine precision, with no drift.

The bottom panel of~\cref{fig:kepler} shows position errors for each method measured against the exact solution.
At first order, the symplectic Euler method's position error is the largest, followed in order by those of the energy--volume split and the Itoh--Abe method.
At second order, the symmetrized Itoh--Abe method has the largest position error, with those of the St\"ormer--Verlet method and the symmetric energy--volume split decreasing in turn.
At fourth order, Forest and Ruth's method is the least accurate, while triple-jump variants of the Itoh--Abe method and the energy--volume split are progressively more accurate.
The energy--volume split is therefore the most accurate family at both second and fourth order, albeit by a smaller margin in the latter case.

We now consider the H\'enon--Heiles system, with the Hamiltonian
\begin{equation}
    \label{eq:henon-heiles}
    H(\mathbf{q}, \mathbf{p}) = \tfrac12\bigl(p_1^2 + p_2^2\bigr) + \tfrac12\bigl(q_1^2 + q_2^2\bigr) + q_1^2 q_2 - \tfrac13q_2^3,
\end{equation}
or, after the linear canonical transformation
\begin{equation}
    \label{eq:hh-transform}
    \begin{pmatrix}
        \mathbf{y} \\
        \mathbf{z}
    \end{pmatrix}
    =
    \begin{pmatrix}
        \mathbf{A} & \mathbf{O}_2 \\
        \mathbf{O}_2 & \mathbf{A}^{-\top}
    \end{pmatrix}
    \begin{pmatrix}
        \mathbf{q} \\
        \mathbf{p}
    \end{pmatrix},
    \qquad
    \mathbf{A} =
    \begin{pmatrix}
        1 & -1/\sqrt{3} \\
        0 & 1/\sqrt{3}
    \end{pmatrix},
\end{equation}
which yields a Hamiltonian amenable to McLachlan and Quispel's methods,
\begin{equation}
    \label{eq:henon-heiles-transformed}
    \tilde H(\mathbf{y}, \mathbf{z}) = \tfrac23 z_1^2 - \tfrac13 z_1 z_2 + \tfrac16 z_2^2 + \tfrac12 y_1^2 + y_1 y_2 + 2y_2^2 + \sqrt{3}\, y_1^2 y_2 + 2\sqrt{3}\, y_1 y_2^2.
\end{equation}
We take the initial values \(\mathbf{q}(0) = (0.1, -0.2)^\top\) and \(\mathbf{p}(0) = (0.3, 0.15)^\top\), giving the energy \(E = H(\mathbf{q}(0), \mathbf{p}(0)) \approx 0.08192\), just under half the escape energy \(1/6\).

\begin{figure}[htbp]
    \centering
    \includegraphics{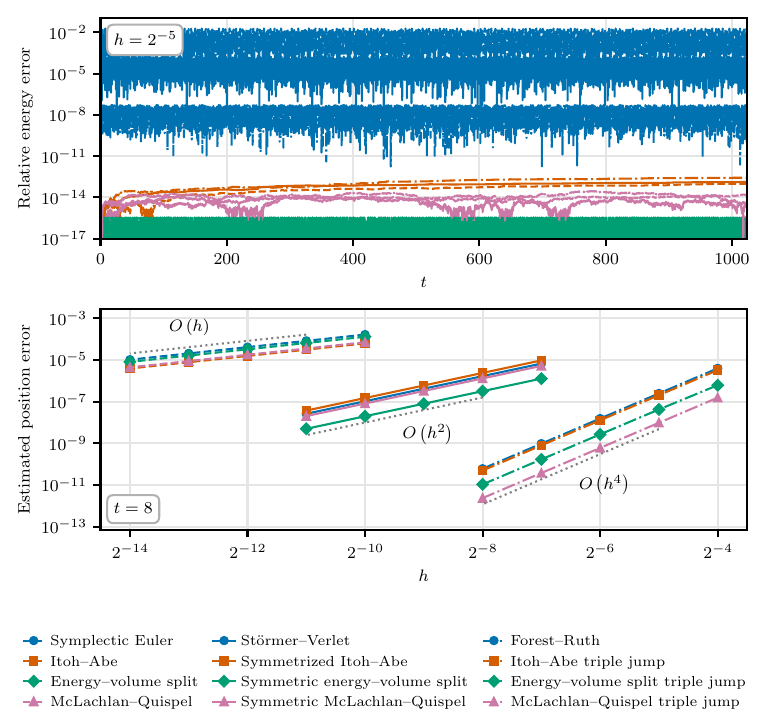}
    \caption{Relative energy error (top) and estimated position error (bottom) for all methods applied to the H\'enon--Heiles system~\cref{eq:henon-heiles}.}
    \label{fig:henon-heiles}
\end{figure}

The top panel of~\cref{fig:henon-heiles} shows the relative energy error for each method applied to the H\'enon--Heiles system.
Unlike in~\cref{fig:kepler}, energy errors for the symplectic methods are more easily distinguished by order while still remaining bounded.
Energy drift for McLachlan and Quispel's methods is lower than that of the discrete-gradient methods.
This is likely because each substep requires only the solution of a \(2 \times 2\) linear system rather than a full nonlinear solve.
As in the previous example, energy errors for the energy--volume split stay at a machine-precision floor, regardless of order.

The bottom panel of~\cref{fig:henon-heiles} shows the estimated position error of each method.
At first order, the symplectic Euler method is the least accurate, but only marginally less so than the energy--volume split.
The Itoh--Abe method and McLachlan and Quispel's method overlap in the same way, with both more accurate than the first pair.
At second order, the symmetric energy--volume split is the most accurate, followed by McLachlan and Quispel's method, the St\"ormer--Verlet method, and the symmetrized Itoh--Abe method.
At fourth order, McLachlan and Quispel's method has the lowest position error, while the triple-jump variant of the energy--volume split is the next most accurate, ahead of Forest and Ruth's method and the Itoh--Abe triple jump.

For our final experiment, we consider an example in which \(\boldsymbol{\xi}\) and \(\boldsymbol{\eta}\) are not empty, namely the motion of a star in the potential of a galaxy with a flat rotation curve,
\begin{equation}
    \label{eq:logarithmic}
    H(\mathbf{q}, \mathbf{p}) = \tfrac12\bigl(p_1^2 + p_2^2 + p_3^2\bigr) + \tfrac12 \ln\biggl(q_1^2 + q_2^2 + \frac{q_3^2}{q_f^2}\biggr), \qquad q_f = 0.9,
\end{equation}
where \(q_f\) is the axis ratio of the equipotential surfaces.
We take the initial values \(\mathbf{q}(0) = (0.2, 0, 0)^\top\) and \(\mathbf{p}(0) \approx (0.55627, 1, 0.55627)^\top\), giving the energy \(E = -0.8\).
\begin{figure}[htbp]
    \centering
    \includegraphics{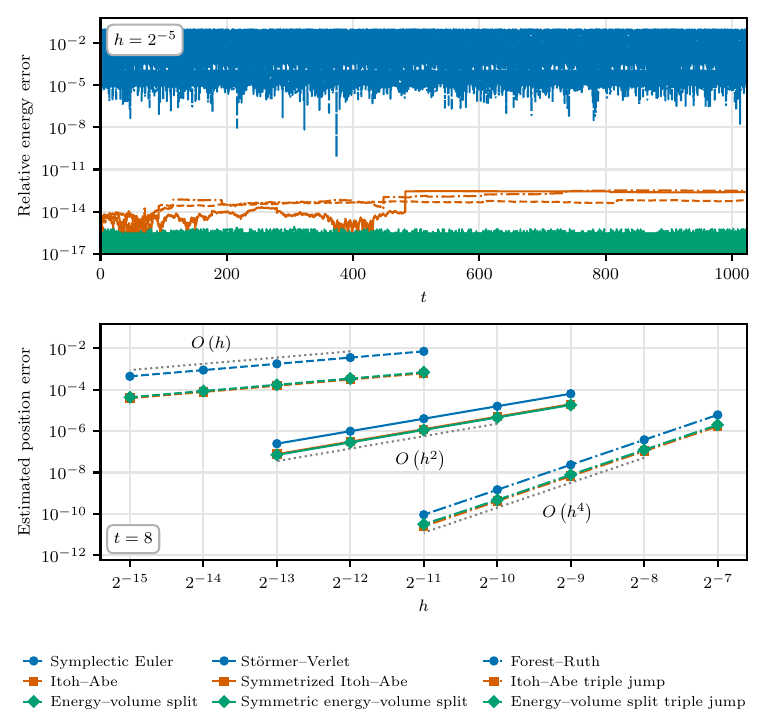}
    \caption{Relative energy error (top) and estimated position error (bottom) for all methods applied to the logarithmic potential~\cref{eq:logarithmic}.}
    \label{fig:logarithmic-potential}
\end{figure}

The top panel of~\cref{fig:logarithmic-potential} shows the relative energy error for each method applied to~\cref{eq:logarithmic}.
As with the planar Kepler problem, the energy errors of the symplectic methods are difficult to distinguish from one another.
The rounding-error-induced drift of the discrete-gradient methods is again clearly visible, while the energy--volume split remains at a machine-precision floor at every order.

The bottom panel of~\cref{fig:logarithmic-potential} shows the estimated position error of each method.
At every order, the symplectic method is the least accurate, though its margin behind the other two families narrows as the order increases.
At first order, the Itoh--Abe method is marginally more accurate than the energy--volume split.
At second order, however, the ranking is reversed, with the symmetric energy--volume split slightly more accurate than the symmetrized Itoh--Abe method.
Fourth order then repeats the first-order ranking, with the Itoh--Abe triple jump outperforming the triple-jump variant of the energy--volume split, though the difference is almost negligible.
Overall, the discrete-gradient methods and the energy--volume split are of comparable accuracy in this example.

\section{Conclusions}
\label{sec:conclusions}
We have constructed and analyzed the energy--volume split, a family of consistent, computationally reasonable methods of arbitrarily high order that conserve energy and preserve volume for every Hamiltonian in the class \(\mathcal{H}\).
The obstruction proved by Tupper for a single degree of freedom does not carry over to this class, giving a partial answer to~\cite[Problem~8]{McLachlan2002}.
We have shown that our methods also compose with rotations applied to the momenta while still conserving energy and preserving volume.
In our experiments, the energy--volume split was more accurate than the symplectic methods and comparable to or more accurate than the discrete-gradient methods, and it was the most accurate second-order method in every example.
Finally, \(\mathcal{H}\) includes all Hamiltonians of the form \(\tfrac12\lvert\mathbf{p}\rvert^2 + V(\mathbf{q})\), which are ubiquitous in science and engineering and give our methods broad applicability.

\section*{Acknowledgments}
The authors thank Boris Andrews for a helpful discussion on the determinants of energy- and volume-preserving methods.
They are also grateful to Zeeshan Ansari and Lana Tilke for patiently proofreading the manuscript.

\raggedbottom
\bibliographystyle{siamplain}
\bibliography{references}
\end{document}